\documentclass[11pt,a4paper]{amsart}
\usepackage[T1]{fontenc}
\usepackage{lmodern,amssymb}
\usepackage[expansion=false]{microtype}
\usepackage[a4paper,left=31mm,right=31mm,top=27mm,bottom=28mm]{geometry}
\usepackage{needspace}
\usepackage[unicode,hidelinks]{hyperref}
\hypersetup{
  pdftitle={The Bollob\'as--Leader conjecture on subsequence sums of zero-sum-free sequences},
  pdfauthor={Jiangtao Peng, Guoqing Wang, and Xiangneng Zeng},
  pdfsubject={Additive combinatorics in finite abelian groups},
  pdfkeywords={Subsequence sums, zero-sum-free sequences, finite abelian groups, BOLLOB\'AS--LEADER CONJECTURE}}
\newtheorem{theorem}{Theorem}[section]
\newtheorem{lemma}[theorem]{Lemma}
\newtheorem{conjecture}[theorem]{Conjecture}
\newtheorem{claim}[theorem]{Claim}
\newcommand{\F}{\mathbb F}
\newcommand{\Z}{\mathbb Z}
\newcommand{\D}{\mathsf D}
\newcommand{\sums}{\Sigma_0}
\newcommand{\proj}{\pi}
\newcommand{\art}[2]{\href{#1}{\emph{#2}}}

\title[A proof of the Bollob\'as--Leader conjecture on subsequence sums]
{A proof of the Bollob\'as--Leader conjecture on subsequence sums}
\author{Jiangtao Peng}
\author{Guoqing Wang}
\author{Xiangneng Zeng}
\date{}
\renewcommand{\keywordsname}{Keywords}
\makeatletter
\renewcommand{\@setkeywords}{\raggedright\keywordsname:\enspace\@keywords\@addpunct.}
\makeatother

\begin{document}
\lefthyphenmin=3
\righthyphenmin=3
\begin{abstract}
Let $G$ be a finite abelian group. For a sequence $S$ over $G$,
let $\Sigma(S)$ denote the set of all sums of nonempty subsequences
of $S$. We call $S$ \emph{zero-sum-free} if $0\notin\Sigma(S)$.
Write $C_n$ for the cyclic group of order $n$.
Bollob\'as and Leader [\emph{Journal of Number Theory}, 1999] conjectured that, for $n\ge2$ and
$0\le k\le n-2$, the minimum of $|\Sigma(S)|$ among all zero-sum-free
sequences $S$ of length $n+k$ over $C_n\oplus C_n$ is $(k+2)n-1$. In this paper we prove this conjecture in full. Furthermore, we show
that for all positive integers $a$ and $b$ with $a\mid b$, every
zero-sum-free sequence $S$ of length $L$ over $G=C_a\oplus C_b$ satisfies
$|\Sigma(S)|\ge b(L-b+2)-1.$
\end{abstract}
\maketitle

\section{Introduction}

Let $G$ be a finite abelian group, written additively. A basic question
in zero-sum theory asks how long a sequence over $G$ can be if no
nonempty subsequence has sum zero. A second question arises when we
fix the length of such a sequence. How few distinct elements of $G$
can occur as sums of its nonempty subsequences?

For a subset $A$ of $G$, this is a question about the cardinality of
the set of subset sums
$$
  \Sigma(A)=\Bigl\{\sum_{g\in B}g:\ \varnothing\ne B\subseteq A\Bigr\}.
$$
Eggleton and Erd\H{o}s~\cite{EE} studied this problem under the
assumption that $0\notin\Sigma(A)$. For a sequence $S=g_1\cdots g_L$
we take subsets of the index set, so that equal terms may be chosen
independently. We write $\Sigma(S)$ for the resulting set of nonempty
subsequence sums and call $S$ \emph{zero-sum-free} if $0\notin\Sigma(S)$.
Following Gao and Leader~\cite{GLd}, we put
$$
 f_G(L)=\min\{|\Sigma(S)|:\ S\text{ is zero-sum-free over }G,\ |S|=L\}
$$
whenever such a sequence exists.

The $L$ nonempty partial sums of a zero-sum-free sequence are
distinct, since equality of two partial sums would give a nonempty
zero-sum subsequence. Thus $f_G(L)\ge L$. If $G$ has exponent $n$
and $L<n$, equality holds by taking $L$ copies of an element of
order $n$. At length $n$ this construction ceases to be zero-sum-free.
The question is how the minimum grows beyond this point.

Consider $G=C_n\oplus C_n$, where $n\ge2$ and $C_n=\Z/n\Z$.
By the rank-two formula for the Davenport constant~\cite{EB,Olson},
the maximum length of a zero-sum-free sequence over $G$ is $2n-2$.
For a basis $(e_1,e_2)$ of $G$ and $0\le k\le n-2$,
the sequence
$$
                       S=e_1^{\,n-1}e_2^{\,k+1}
$$
is zero-sum-free and has length $n+k$. Its sums, including the empty
sum, are precisely the $n(k+2)$ distinct elements $ie_1+je_2$ with
$0\le i<n$ and $0\le j\le k+1$. In 1999, Bollob\'as and
Leader~\cite[Conjecture~6]{BL} conjectured that this construction
minimizes the number of subsequence sums.

\begin{conjecture}[Bollob\'as and Leader]\label{conj:BL}
Let $n\ge2$ and $0\le k\le n-2$ be integers. Then
$$
                  f_{C_n\oplus C_n}(n+k)=(k+2)n-1.
$$
\end{conjecture}

Gao and Leader~\cite{GLd} proved the case $k=0$ when $\gcd(n,6)=1$,
and Sun~\cite{Sun} settled this case for all $n$. The cases $k=1$,
$2$ and $3$ were proved by Gao, Li, Peng and Sun~\cite[Theorem~1.1]{GLPS},
Yuan~\cite[Theorem~1.4]{Yuan}, and Peng, Li, Liu and
Huang~\cite[Theorem~1.5]{PLLH},
respectively. Sun, Li and Peng~\cite{SLP} proved the case $k=n-3$,
and the endpoint $k=n-2$ follows from maximality, as observed
in~\cite[\S6]{GLPS}. J.~Peng and Y.~Peng~\cite[Theorem~1.4]{PP}
settled the case $n=8$.

For prime $n$, the bound for $k\le n-3$ follows from
Matom\"aki's theorem on multisets~\cite[Theorem~5]{Mat}, since
each subgroup of order $n$ contains at most $n-1$ terms of a
zero-sum-free sequence. Peng, Qu and Li~\cite[Theorem~4]{PQL} also
characterized the sequences attaining the minimum in the prime
case. For related inverse results see Wang and Peng~\cite{WP}.
Peng, Wang, Hu and Li~\cite[Conjecture~4.1]{PWHL} restated
Conjecture~\ref{conj:BL} in their study of sums of prescribed
length. More recently, Uyar~\cite[\S25]{Uyar} reported the case
of sequences with at most two distinct terms for arbitrary $n$.

In this paper we prove Conjecture~\ref{conj:BL} in full.
In fact, we prove the rank-two case of the more general conjecture of
Gao, Li, Peng and Sun~\cite[Conjecture~6.2]{GLPS}.
For $C_a\oplus C_b$ with $a\mid b$ and $a\ge3$, Peng and
Hui~\cite[Theorem~1.5]{PH} established the bound at length $a+b-3$.
To state our result, we include the empty sum and write
$\sums(S)=\Sigma(S)\cup\{0\}$.

\begin{theorem}\label{main}
Let $a$ and $b$ be positive integers with $a\mid b$, and let $S$ be
a zero-sum-free sequence of length $L$ over $G=C_a\oplus C_b$.
Put $E=\sums(S)$. Then
$$
                  |E|\ge b(L-b+2).
$$
If $a$ is odd, there exists a subgroup $J\le G$ contained in $E$
such that
$$
             |E\cup(E+d)|\ge b(L-b+3)\qquad\text{for every }d\in G\setminus J.
$$
\end{theorem}

For $b-1\le L\le a+b-2$, take $b-1$ copies of a generator of
the second summand and $L-b+1$ copies of a generator of the first.
Counting as above gives $|E|=b(L-b+2)$.
Together with the partial sum bound this gives
$$
 f_{C_a\oplus C_b}(L)=
 \begin{cases}
 L &\text{if }0\le L\le b-1,\\
 b(L-b+2)-1 &\text{if }b\le L\le a+b-2.
 \end{cases}
$$
In particular, setting $a=b=n$ and $L=n+k$ proves
Conjecture~\ref{conj:BL}.

\section{Notation and terminology}\label{sec:notation}

We follow the usual conventions of zero-sum theory, as in~\cite{GG}.
For $g\in G$ let $\operatorname{ord}(g)$ denote its order. The
exponent $\exp(G)$ is the least positive integer $n$ such that
$ng=0$ for every $g\in G$. We write a sequence as a formal product
$$
 S=g_1\cdots g_L=\prod_{g\in G}g^{\mathsf v_g(S)},
 \qquad |S|=L,\qquad \sigma(S)=\sum_{i=1}^{L}g_i,
$$
where $\mathsf v_g(S)$ is the multiplicity of $g$. Thus the product
$ST$ denotes concatenation, whereas $\sigma(S)$ is an element of $G$.
A subsequence $T\mid S$ is obtained by selecting a set of positions.
We denote the complementary subsequence by $S\setminus T$.
Disjointness always refers to positions. We have
$$
 \Sigma(S)=\{\sigma(T):T\mid S,\ |T|>0\},
 \qquad \sums(S)=\{\sigma(T):T\mid S\}.
$$
The empty sequence has sum zero. A \emph{zero-sum subsequence} is
a nonempty $T\mid S$ with $\sigma(T)=0$. It is \emph{short} if
$|T|\le\exp(G)$.

For sets $A,B\subseteq G$ we write $A+B=\{x+y:x\in A,\ y\in B\}$
and $A+d=A+\{d\}$. In particular,
$$
 \sums(ST)=\sums(S)+\sums(T),\qquad
 \sums(Sd)=\sums(S)+\{0,d\}.
$$
Let $\proj:G\to V$ be a surjective homomorphism. We apply $\proj$
termwise to sequences. A \emph{projected zero block} is a nonempty
subsequence $U$ such that $\sigma(\proj(U))=0$. Its sum $\sigma(U)$
in $G$ belongs to $\ker\proj$. Such a block is short if
$|U|\le\exp(V)$. A representation of $y\in V$ by $S$
is a subsequence $T\mid S$ with $\proj(\sigma(T))=y$. Its sum
$\sigma(T)$ is a \emph{lift} of $y$, and the set of all such lifts
is the \emph{fiber} $\sums(S)\cap\proj^{-1}(y)$. We say that $S$
covers $V$ if $\sums(\proj(S))=V$.

If $K\le\ker\proj$, the projection induces a map $G/K\to V$.
For a subgroup $F\le V$, a \emph{section} over $F$ is a homomorphism
$f:F\to G/K$ whose composition with that map is the identity on $F$.
Its image is a subgroup of $G/K$ projecting isomorphically onto $F$.
We shall use the following observation. If the sums of $T$ represent
every element of $f(F)$ modulo $K$ and $K\subseteq\sums(W)$, then
the full preimage of $f(F)$ in $G$ is contained in $\sums(W)+\sums(T)$.

The Davenport constant $\D(G)$ is the least positive integer $l$
such that every sequence of length $l$ over $G$ contains a zero-sum
subsequence. Kruyswijk and Olson~\cite{Olson} independently
proved the following formula for groups of rank at most two
(see van Emde Boas~\cite[pp.~1--2 and Theorem~3.8]{EB}).
$$
             \D(C_a\oplus C_b)=a+b-1\qquad(a\mid b).
$$
Thus the maximum length of a zero-sum-free sequence over
$C_a\oplus C_b$ is $a+b-2$.

Let $p$ be an odd prime. A \emph{direction} in the plane $V=\F_p^2$
is a one-dimensional subspace. We call a sequence over $V$
\emph{capped} if all its terms are nonzero and each direction contains
at most $p-1$ terms, counted with multiplicity. We call it
\emph{balanced} if at least $p-1$ terms lie outside each direction.
We use the following results about zero sums.
\begin{enumerate}
\item[(i)] Every sequence of $2p-1$ terms over $C_p$ contains a zero-sum
subsequence of length $p$ by the Erd\H{o}s--Ginzburg--Ziv
theorem~\cite{EGZ}.
\item[(ii)] A sequence over $V$ of length $2p-2+v$, where $1\le v\le p$,
contains a zero-sum subsequence of length at most $2p-v$
by Wang and Zhao~\cite[Theorem~2]{WZ}
(see also~\cite[Theorem~1.1]{EG}, with $k=v-1$).
In particular, $3p-2$ terms suffice for a short zero-sum subsequence.
\item[(iii)] A sequence over $V$ of length $3p-3$ with no short
zero-sum subsequence consists of $p-1$ copies of each of three
vectors in distinct directions. The assertion on multiplicities is
Property~C. It follows from Reiher's proof of Property~B for
primes~\cite[Theorem~10.2 and \S11]{Reiher} and the implication
from Property~B to Property~C proved by Gao and
Geroldinger~\cite[Theorem~10.7]{GG99}. See also~\cite{GL}.
The directions are distinct because $p$ terms in one direction
would contain a zero-sum subsequence.
\item[(iv)] If $2\le v\le p-2$ and a sequence over $V$ of length
$2p-2+v$ has no zero-sum subsequence of length at most $2p-1-v$,
then it is of the form $e_1^{p-1}e_2^{p-1}(e_1+e_2)^v$ for a
basis $(e_1,e_2)$ of $V$ by Ebert and Grynkiewicz~\cite[Theorem~1.4]{EG}.
\end{enumerate}

\section{Proof of the main theorem}\label{sec:proof}

We prove Theorem~\ref{main} by induction on $a$, simultaneously
for all multiples $b$ of $a$. For odd $a$ we prove the two
inequalities together. We refer to the second inequality, for
$|E\cup(E+d)|$, as the \emph{shift bound}. If $p$ is the least
prime divisor of $a>1$, the quotient $G/pG$ is a plane over $\F_p$.
Extracting disjoint projected zero blocks gives a zero-sum-free sequence of
block sums in $pG$. Its subsequence sums supply elements in every
fiber represented by the remaining terms.

There are two ways to increase this count in a fiber. We can leave
an additional block unused in a representation, or we can find two
representations whose lifts differ by an element outside the
subgroup supplied by the shift bound for the sequence of block
sums. We first establish the
plane estimates needed for the latter argument. We then choose
the blocks so as to retain enough terms in one direction for these
estimates to apply. Once the odd case is established, we handle
even $a$ by induction using only the bound on $|E|$.

Here we require
the exceptional subgroup $J$ to lie in $E$. This inclusion lets
us use zero-sum-freeness to rule out certain differences of lifts.

Fix an odd prime $p$. In $C_p$ each nonzero term increases the
number of sums of the
preceding terms by at least one until all $p$ residues occur.
Indeed, a nonempty set invariant under a nonzero translation is the
whole group. We refer to this observation as cyclic growth.

We identify $V$ with the additive group of $\F_p^2$ and use the group algebra
$$
 R=\F_p[V]=\F_p[x,y]/(x^p,y^p),\qquad X=1+x,\quad Y=1+y.
$$
Write $[s]=X^iY^j$ for $s=(i,j)$. The order of a nonzero element
of $R$ is the least total degree of a monomial in $x,y$ occurring
with nonzero coefficient. The zero element has order $+\infty$.
If an element has order at
least $d$, its coefficients in the group basis, as a function of
$(i,j)$, are given by a polynomial of total degree at most $2p-2-d$.
This is the two-variable case of the degree bound in the
Berman--Charpin theorem~\cite{Charpin}. For a direct proof, note
that the identity element represents the point mass
$(1-i^{p-1})(1-j^{p-1})$, and multiplication by $x$ or $y$ takes a
finite difference. A nonzero function of degree at most
$e\le p-1$ has support of size at least $p(p-e)$. To see this,
take its degree $c$ in $i$. The leading coefficient, a polynomial in $j$, has
at most $e-c$ roots. For each of the remaining values of $j$ there
are at most $c$ roots in $i$. Hence the support has size at least
$$
           (p-e+c)(p-c)=p(p-e)+c(e-c)\ge p(p-e).
$$

For the first inequality in the prime case we use the
finite-difference argument also given by Uyar~\cite[\S25]{Uyar}. For a zero-sum-free sequence
$S$ of length $l$ in $V$, the product of
$1-[s]$ over its terms has coefficient 1 at zero and order at least
$l$. Thus $l\le2p-2$ and its support gives
$|\sums(S)|\ge p(l-p+2)$ for $l\ge p-1$. The bound for shorter
sequences follows from partial sums. For the shift bound, put
$$
 P=\prod_{i=1}^{l}(1-[s_i]),\qquad J=\{d\in V:[d]P=P\},
$$
where $s_1,\ldots,s_l$ are the terms of $S$. This stabilizer $J$
is the subgroup $H_S$ used by Gao, Peng and Zhong~\cite[Lemma~3.10]{GPZ}.
Since the coefficient of $P$ at zero is $1$, the subgroup $J$ lies
in the support of $P$, hence in $\sums(S)$. If $d\notin J$, then
$(1-[d])P$ is nonzero, has order at least $l+1$ and has support in
$\sums(S)+\{0,d\}$. The same support estimate gives the shift
bound when $l+1\ge p-1$. Otherwise $p(l-p+3)\le0$.
This proves both assertions for $a=b=p$.

We also need bounds when the projection of a zero-sum-free sequence
contains nonempty zero sums. For $p\le l\le2p-3$ the bound below
was conjectured by Martin, Peilloux and Wong~\cite[Conjecture~1.6]{MPW}
and proved by Matom\"aki~\cite[Theorem~5]{Mat}. The case $l=2p-2$
also appears in Gao, Peng and Zhong~\cite[Theorem~3.12]{GPZ}.
The covering result for $l\ge2p-1$ is due to C.~Peng~\cite[Theorem~2]{CP}.

\begin{lemma}\label{plane}
Let $S$ be a capped sequence over $V$ of length $l\ge p-1$. Then
$$
 |\sums(S)|\ge\begin{cases}
 p(l-p+2)&p-1\le l\le 2p-3,\\
 p^2-1&l=2p-2,\\
 p^2&l\ge 2p-1 .
 \end{cases}
$$
If one sum is missing at length $2p-2$, a nonempty zero sum exists.
Any balanced sequence of at least $2p-1$ nonzero terms covers $V$.
\end{lemma}

\begin{proof}
We include a proof because we shall use the deletion argument
again. It extends the maximal subproduct argument
of~\cite[Theorem~3.12]{GPZ}.
Write the terms as $s_1,\ldots,s_l$. For $l\le 2p-2$ put $e=2p-2-l$ and
$P_I=\prod_{j\notin I}([s_j]-1)$ for sets $I$ of deleted indices.
Every such product has support in the original sumset. If
$P_\varnothing\ne0$, the polynomial bound above suffices. Otherwise
suppose the sumset is incomplete and select a smallest $I$ with
$P_I\ne0$. All its deleted directions preserve $P_I$ by translation,
since reinserting any one factor gives zero. Two independent
directions would give full support. Thus each minimum deletion set
is collinear.

Fix $i\in I$, write $I'=I\setminus\{i\}$, and choose a linear form
$\phi$ with $\phi(s_i)=1$. The derivation $[s]\mapsto\phi(s)[s]$
applied to $P_{I'}=0$ gives
\begin{equation}\label{der}
        0=\sum_{j\notin I'}\phi(s_j)[s_j]P_{I'\cup\{j\}} .
\end{equation}
For $s_j=c s_i$, $1\le c<p$, the summand equals $P_I$.
Indeed for $j\ne i$ the two products are related by
$$
 P_I=(1+[s_i]+\cdots+[s_i]^{c-1})P_{I'\cup\{j\}} .
$$
The rightmost product is invariant along $s_j$, hence along $s_i$,
so the multiplier acts by $c$. The case $j=i$ follows directly.
Thus the line contributes a nonzero multiple of $P_I$ since between one and $p-1$ of its terms remain. By~\eqref{der}
there is a nonzero summand from another direction. This forces
$I'=\varnothing$ by collinearity of minimum deletion sets.

We have obtained nonzero single-deletion products invariant along
two independent directions. Each has coefficient degree at most
$e+1$. Restricting to a transverse line shows it vanishes on at most
$e+1$ parallel lines. Thus at most $(e+1)^2$ points are missing.
For $e=0$ this gives the stated bound. For $1\le e\le p-3$ it is
at most $pe$, since $e(p-e-2)\ge1$. At $l=p-1$, growth by
nonzero terms gives at least $p$ sums since a nonempty invariant
set contains a whole line. At $l=p$ take any direction with
$1\le h\le p-1$ terms. The terms on it and the projection of
the others to the cyclic quotient give at least
$(h+1)(p-h+1)\ge2p$ sums.

At length $2p-2$ a missing sum implies a nonempty zero sum by the
zero-sum-free bound already proved. One further nonzero term fills
a single missing point. Finally, a balanced sequence with $p-1$ or more
terms on a line covers both that line and its quotient by subsums
of disjoint parts. All other balanced sequences here are capped.
\end{proof}

\begin{lemma}\label{lem:missing}
Let $Z$ be a zero-sum-free sequence over $V$ of length $2p-3$,
with at most $p-2$ terms in any one direction. Then $\sums(Z)$
misses at most two points of $V$. If two points are missing, the
line through them does not contain zero.
\end{lemma}

\begin{proof}
We first recall the affine-line argument of van Emde
Boas~\cite[proof of Theorem~2.8]{EB}. Write $Z=s_1\cdots s_{2p-3}$.
The coefficient
function $f$ of $\prod_i(1-[s_i])$ has degree at most
one and $f(0)=1$. Every missing point is a zero
of $f$. Thus, if there is any missing point, $f$ is nonconstant
and all missing points lie on an affine line
$\lambda(x)=c$ with $\lambda$ a nonzero linear form and $c\ne0$.
This proves the second assertion. Suppose that three points are missing.
For $a_i=\lambda(s_i)\ne0$, deleting the $i$-th factor gives
a polynomial $f_i$ of degree at most two. It vanishes at each
missing point $x$ and at $x-s_i$, since a representation of either
by the remaining terms would give a representation of $x$ by $Z$. Thus it vanishes
on two whole parallel lines by univariate restriction. Factoring
in coordinates with first variable $\lambda$ gives
$$
 f_i=C_i(\lambda-c)(\lambda-c+a_i),\qquad
 f(x)=f_i(x)-f_i(x-s_i)=2C_i a_i(\lambda(x)-c).
$$
Since $f_i(0)=f(0)=1$, we obtain $a_i=-c$.

Let $m$ be the number of terms outside $\ker\lambda$ and
$h=2p-3-m$. Since $h\le p-2$, we have $m\ge p-1$. Among the $m$ terms take $m-p+1$
disjoint pairs of unequal vectors, by sorting equal entries together
and pairing positions $i$ and $i+p-1$ for $1\le i\le m-p+1$.
No pair has equal entries, since a run of equal vectors has length
at most $p-2$. The pairs are disjoint because $m\le2p-3$.
Selecting one from each pair and all unpaired terms gives $p-1$
terms whose sum lies on $\lambda=c$, since $(p-1)(-c)=c$ in
$\F_p$. Switching the chosen member of a pair adds a nonzero element
of $\ker\lambda$. These differences and the $h$ terms on
$\ker\lambda$ give at least
$(m-p+1)+h+1=p-1$ points on $\lambda=c$ by cyclic growth.
This contradicts the assumption that three points are missing.
\end{proof}
The next lemma counts residues for which two representations
give different elements of the original group. We require a lower
bound on the number of terms in just one direction.

\begin{lemma}\label{variation}
Let $M$ be a finite abelian group generated by at most two elements,
and let $\proj:M\to V$ be a surjective homomorphism with nontrivial kernel. Suppose a generating
sequence $D$ of $M$ projects to a capped sequence of length $2p-2+w$,
$1\le w\le p-1$, with at least $w$ entries on one direction.
Then at least $pw$ points of $V$ have two distinct lifts in $\sums(D)$.
\end{lemma}

\begin{proof}
Divide out a maximal proper subgroup of the kernel. It suffices to
distinguish lifts in this quotient. The new kernel has prime order
$\ell$. If $\ell\ne p$ the primary decomposition gives
$V\oplus C_\ell$. If $\ell=p$, the quotient has order $p^3$,
cannot be cyclic, and cannot be elementary abelian of rank three.
It is $C_p\oplus C_{p^2}$ and its kernel is the subgroup of
$p$-multiples.

Suppose first that $\ell\ne p$. Regard the last coordinates of
the terms in $V\oplus C_\ell$ as labels in $C_\ell$. At least one
label is nonzero since the terms generate $V\oplus C_\ell$.
Call a point \emph{varied} if it has two representations with
different sums of labels. On adjoining a term whose projection is
$s$, the new set of varied points contains the old set and its
translate by $s$.
Choose coordinates so that a direction containing $h\ge w$ terms
is horizontal. Let $D'$ consist of the remaining terms. For each
horizontal row $R$ let $k_R$ be the number of points of $R$
represented by $D'$. Write $k=k_R$ when the row is fixed.

If some horizontal label is nonzero, at least
$\max(0,k+h-p)$ points of this row become varied. Indeed if
$k+h>p$, use $p-k$ horizontal terms to fill the row, leaving a term
with nonzero label. Adding this term forces a varied point. Otherwise
the unique label on the row would increase by a fixed nonzero amount
on each step around a cycle of length $p$, impossible in $C_\ell$.
The remaining horizontal terms now grow the varied set by at least
one each until the row is full.

Since $|D'|=2p-2+w-h$, Lemma~\ref{plane} gives
$\sum_R k_R\ge p(p+w-h)$ unless $h=w$ and $D'$ misses one point.
Outside this exceptional case, the number of varied points is at least
$$
 \sum_R\max(0,k_R+h-p)\ge p(p+w-h)+p(h-p)=pw.
$$
In the exceptional case the estimate is short by one. If $D'$
already has a varied point, adding the horizontal terms gives at
least $h+1$ varied points in that row, making up the deficit.
If $D'$ has no varied point but has a term with a nonzero label,
take the direction of that term as horizontal and remove its
$h'$ terms. Each new row has at most $p-h'$ points by the row
argument just proved. Their total is at least $p(p-h')$ by
Lemma~\ref{plane} at length $2p-2-h'$. Thus every row has exactly
$p-h'$ points, and reinsertion fills every row, a contradiction.
If all labels of $D'$ are zero, adding a horizontal term of nonzero
label makes every position varied in any complete row. This also
makes up the deficit.

Suppose now that all $h$ horizontal labels are zero. For $w=1$ the
preceding case applies with the direction of any nonzero label.
For $w\ge2$ set $d=p-h$ and $m=h-w$. At least $d+w-1$ rows have
two different label sums from $D'$, allowing different horizontal
positions. Indeed $D'$ has $p-2+d+w$ terms of nonzero vertical
coordinate. Choose $p-1$ to cover the vertical quotient, leaving
one with nonzero label among the $d+w-1$ others. As in the cycle
argument above, adding that term and then the others gives the
claim.

In each such row at least
$$
                        \min(h+1,k+2h-p)
$$
positions become varied. If one already was varied, use cyclic
growth. Otherwise partition the $k\ge2$ positions into two nonempty
sets with disjoint label sets. After the horizontal additions, their
sizes are at least the old sizes plus $h$, capped at $p$.
Their intersection proves the estimate. Relative to $h+1$ the
loss is at most $d-1$, and there is no loss for $k\ge d+1$.

At most $m$ rows can have $k<d+1$. Indeed the plane product for
$D'$ has coefficient degree at most $m$. If nonzero, it vanishes
identically on at most $m$ rows, and every other row has at least
$p-m=d+w$ positions. If zero and the sumset is incomplete, the
proof of Lemma~\ref{plane} supplies a nonzero single-deletion
product invariant in a nonhorizontal direction, of coefficient degree
at most $m+1$. All rows of its support are translates and each
has at least $p-m-1\ge d+1$ points. A complete sumset needs no
argument. Hence the number of varied points is at least
$$
             (d+w-1)(h+1)-m(d-1)=pw+d-1\ge pw .
$$

It remains to consider $\ell=p$, when the quotient is
$C_p\oplus C_{p^2}$.
In this case the upper bound of $p-1$ terms
per direction suffices.
Choose coordinates so the map to $V$
reduces the second coordinate modulo $p$. Work in
$$
 \F_p[C_p\oplus C_{p^2}]=\F_p[x,y]/(x^p,y^{p^2}),\qquad
 X=1+x,\quad Y=1+y.
$$
Let $g_j$ denote the group elements of the sequence in this algebra,
and $s_j=(a_j,b_j)$ their projections. For $|I|\le w-1$ write
$$
        \prod_{j\notin I}(g_j-1)=y^p N_I \pmod {y^{2p}},
        \qquad N_I\in R.
$$
This is possible since the order is at least $2p-1$ and $x^p=0$.
Here multiplication by $y^p$ identifies $R$, as a vector space,
with $(y^p)/(y^{2p})$ in the larger algebra. Let $c_{ijh}$ be the
coefficient of $X^iY^{j+ph}$ in the product before reduction, with
$0\le i,j,h<p$. Since $(Y^p)^h\equiv1+hy^p\pmod{y^{2p}}$,
comparison in the basis $X^iY^j,\ y^pX^iY^j$ gives
$$
 \sum_{h=0}^{p-1} c_{ijh}=0,\qquad
 [X^iY^j]N_I=\sum_{h=0}^{p-1}h\,c_{ijh}.
$$
Thus a nonzero coefficient of $N_I$ requires at least two distinct
values of $h$ with $c_{ijh}\ne0$. They give two different lifts of
$(i,j)$ in $\sums(D)$. After division by $y^p$ the order of $N_I$
is at least $p-2+w-|I|$, so its coefficient function has degree at
most $p-w+|I|$.

We first show that for $w=1,2$ the homogeneous part of degree
$2p-2+w$ in the undeleted product is nonzero modulo $(x^p,y^{2p})$.
Otherwise $P=\prod_j(a_jx+b_jy)$ belongs to that ideal. Every term
of $P$ with $x$-degree less than $p$ must then have $y$-degree at
least $2p$, and hence $x$-degree at most $w-2$. Thus
$$
           F(z)=P(z,1)=z^pD(z)+C(z),\qquad \deg C\le w-2 .
$$
At most $p-1$ terms have $a_j=0$, so $n=\deg F\ge p$. Every
root lies in $\F_p$ and has multiplicity less than $p$, since equal
roots come from the same direction. If $C=0$, the root $0$ has
multiplicity at least $p$, a contradiction. This leaves only
$w=2$ and $C$ a nonzero constant. Then $F'=z^pD'$.
The polynomial $F'$ is nonzero, since otherwise $F$ would
be a $p$-th power. All roots of $F$ are nonzero, so each root of
multiplicity $r$ in $F$ has multiplicity at least $r-1$ in $D'$.
It follows that $\deg D'\ge n-(p-1)$, contrary to $\deg D'\le n-p-1$. This proves $N_\varnothing\ne0$ for those lengths.
Its coefficient degree is at most $p-w$, giving the required
$pw$ points for $w=1,2$.

For $w\ge3$ deleting any $w-2$ indices gives the case $w=2$.
Choose a smallest $I$ with $N_I\ne0$. If $I$ is empty, the
coefficient degree gives $pw$ points immediately. Otherwise
$|I|\le w-2$ and $N_I$ is invariant along each deleted projection.
Indeed on $y^p R$ modulo $y^{2p}$ multiplication by a group
element acts through its projection. Two independent deleted
directions give full support.

Suppose that every minimum deletion removes terms in a single
direction. Fix $i\in I$, put $I'=I\setminus\{i\}$ and choose
$\phi$ with $\phi(s_i)=1$ as in Lemma~\ref{plane}. The derivation
$g\mapsto\phi(\proj(g))g$ annihilates $y^p=Y^p-1$ and preserves
$(y^{2p})$. Applying it to the product with $I'$ omitted and using
$N_{I'}=0$ gives, after division by $y^p$,
$$
     0=\sum_{j\notin I'}\phi(s_j)[s_j]N_{I'\cup\{j\}}\quad\text{in }R.
$$
When $s_j=c s_i$ and $j\ne i$, the product with both factors
omitted has $|I|+1\le w-1$ deletions, so it too is divisible by
$y^p$. Thus the comparison of the two products following~\eqref{der}
applies in $R$. As before we get two nonzero single-deletion products
invariant along independent directions. Their supports together
miss at most $(p-w+1)^2\le p(p-w)$ points, since
$(p-w)(w-2)\ge1$. This proves the lemma.
\end{proof}

\begin{proof}[Proof of Theorem~\ref{main}]
We first prove both assertions for odd $a$ by induction on $a$.
For the shift bound we must find a single subgroup $J$ that
works for every $d$ outside it.
Whenever $|E|\ge b(L-b+3)$, we may take $J=\{0\}$.

For $a=1$ the $L+1$ partial sums are distinct and $L\le b-1$.
At length $b-1$ use $J=G$. At length $b-2$ a nonzero translate
fills the only possible missing point, so take $J=\{0\}$. At shorter
lengths $b(L-b+3)\le0$. We have already proved the case $a=b=p$
for $p$ prime.

Let $p$ be the least prime divisor of $a>1$, put $b=pq$, and
assume $q\ge2$. The map $\proj:G\to V=G/pG$ has kernel
$H=pG\simeq C_{a/p}\oplus C_q$. By the induction hypothesis both conclusions hold
for $H$ and for $C_{a/p}\oplus C_b$.

For $L\le b-1$, partial sums give $|E|\ge L+1\ge b(L-b+2)$.
The shift bound is trivial for $L\le b-3$. At $L=b-2$, only
$|E|=b-1$ needs consideration. Every ordering then visits the whole of $E$ by
partial sums. Swapping adjacent entries changes at most one partial
sum, so cannot change that sum either. All entries are equal, of
order $b$ since this order divides $b$ and is at least $b-1$.
Thus $E$ consists of all but one element of a cyclic subgroup of
order $b$. A nonzero shift in this subgroup fills the missing
point, and a shift outside it gives a disjoint translate.
Thus the shift bound holds with $J=\{0\}$.
Henceforth $L\ge b-1$.

Suppose first that there is a subgroup $G_0$ of index $p$
such that only $r\le p-2$ terms of $S$ lie outside $G_0$.
There are $h=L-r\ge b-p+1$ terms in $G_0$. Since $pG\le G_0$,
the exponent of $G_0$ is divisible by $q$ and divides $pq$.
If it were $q$, the rank-two Davenport constant formula would
give $h\le 2q-2<b-p+1$, a contradiction.
Thus $G_0\simeq C_{a/p}\oplus C_b$ by its order and exponent.

Set $R=r$ when counting $E$ and $R=r+1$ when counting
$E\cup(E+d)$ for $d\notin G_0$.
The $R$ terms outside $G_0$ have nonzero images in $G/G_0\simeq C_p$.
Since $R\le p-1$, cyclic growth gives at least $R+1$ quotient sums,
each contributing a translate of the sums of the $h$ terms in $G_0$. If $h\ge b-1$,
induction gives at least $(R+1)b(h-b+2)\ge b(h+R-b+2)$ points.
If $h<b-1$, the $h+1$ partial sums suffice since
$$
 (R+1)(h+1)-b(h+R-b+2)=(b-h-1)(b-R-1)\ge0.
$$
For shifts inside $G_0$ and $h\ge b-2$,
take its inductive subgroup $J$. Then $J\subseteq E$ and outside
$J$ the shift bound follows from
$(r+1)b(h-b+3)\ge b(L-b+3)$. If $h\le b-3$, even without a shift
the surplus over $b(L-b+3)$ is
$(b-h-1)(b-r-1)-b\ge0$, using $b\ge2p$. This settles the case.

We may now assume that $\proj(S)$ is balanced, since the preimage
of any direction is a subgroup of index $p$. We call the terms
of $S$ ordinary and $d$ the extra term. In particular, the extra
term is never used in forming the following blocks.

Choose disjoint subsequences $U_1,\ldots,U_t$ of $S$ whose
projections are short zero-sum subsequences, and write
$$
 S=U_1\cdots U_tT,\qquad
 W=\sigma(U_1)\cdots\sigma(U_t),\qquad A=\sums(W)\subseteq H.
$$
Before specifying how to choose the blocks, we determine how
many sums the remainder $T$ must supply. Put
$$
 r=|T|,\qquad v=r-2p+2,\qquad B=q(t-q+2),
 \qquad \delta=pt+r-L=\sum_{i=1}^{t}(p-|U_i|).
$$
In particular $\delta\ge0$.
A zero sum in $W$ would give a zero sum in $S$ by taking the
union of the corresponding blocks. Thus $W$ is zero-sum-free,
and remains so after we append the sums of any disjoint projected
zero blocks in $T$. By induction $|A|\ge B$
and some subgroup $K\le H$ satisfies
\begin{equation}\label{K}
 K\subseteq A,\qquad |A+\{0,h\}|\ge B+q\quad(h\in H\setminus K).
\end{equation}
Substituting $L=pt+r-\delta$ and $b=pq$ into the two bounds
of Theorem~\ref{main} gives
\begin{equation}\label{target}
 \begin{aligned}
 b(L-b+2)&=p^2B+pq(v-\delta),\\
 b(L-b+3)&=p^2B+pq(v+1-\delta).
 \end{aligned}
\end{equation}
A representation of $y\in V$ by $T$ with sum $x$ gives the set
$x+A$ in the fiber over $y$. This supplies at least $B$ elements.
We count an \emph{increment} for each additional $q$ elements
guaranteed in a fiber. In particular, a lower bound of $B+jq$
gives $j$ increments. We use two observations.
\begin{enumerate}
\item[(a)] If the representation leaves $j$ disjoint projected zero
blocks unused in $T$, append their sums to $W$ to form $W'$.
Then $x+\sums(W')$ lies in the same fiber and
$|\sums(W')|\ge q(t+j-q+2)=B+jq$ by induction.
We say that the representation \emph{reserves} these blocks.
\item[(b)] If $x,x'$ are two lifts of $y$ with $x'-x\notin K$, then
$$
 |(x+A)\cup(x'+A)|=|A+\{0,x'-x\}|\ge B+q
$$
by~\eqref{K}. For the shift bound, either representation may use $d$.
may use $d$.
\end{enumerate}
We add increments over distinct fibers. To use (b) after (a) in the
same fiber, both representations must reserve the same blocks,
and we apply~\eqref{K} to $W'$ with its own subgroup. Thus, when
all $p^2$ points are represented, the two bounds in~\eqref{target}
require $p(v-\delta)$ and $p(v+1-\delta)$ increments, respectively.

\begin{claim}\label{detect}
Suppose a sequence $D$ of remaining terms, possibly including $d$, has
capped projection of length $2p-2+w$, $1\le w\le p-1$, with at
least $w$ terms on a direction. Then
$|A+\sums(D)|\ge p^2B+pwq$ unless the subgroup generated by $D$
in $G/K$ projects isomorphically to $V$.
\end{claim}
\begin{proof}
By Lemma~\ref{plane}, $D$ covers $V$. Let $M$ be the subgroup
generated by the images of the terms of $D$ in $G/K$. Its preimage
in $G$ projects onto a cyclic subgroup of $C_a$ with kernel contained
in $C_b$. Thus this preimage, and hence $M$, has at most two
generators. If the map $M\to V$ has nontrivial kernel,
Lemma~\ref{variation} gives at least $pw$ fibers with two lifts
distinct modulo $K$. Observation (b) proves the claim.
To exclude the exception, it suffices to find a projected zero block
in $D$ consisting of ordinary terms. If $M\to V$ were an isomorphism,
the sum $h$ of this block would lie in $K$. Then $-h\in K\subseteq A$,
giving a nonempty zero-sum subsequence of $S$.
\end{proof}

We now choose the blocks $U_1,\ldots,U_t$. First remove
all terms projecting to zero as singleton blocks.
There are at most $a/p+q-2$ such terms, by the Davenport constant
of $H$. Thus $r\ge(p-2)q+1$ and if $a=p$ then $r\ge(p-1)q$.
In particular $r\ge2p-1$ with just two possible exceptions.
If $q=2$, then $a/p\mid q$ and $a$ is odd, so $a=p$, and $r=2p-2$
requires one singleton filling $H=C_2$ by its sums. For $p=q=3$
and $a=9$, $r=4$ requires four singletons, filling $H=C_3^2$
by the prime case. In either situation the remaining projection
must be zero-sum-free, hence covers $V$ by the prime case and
$E=G$. These are all exceptions since for $a>p$ we have $q\ge p$.

The remaining projections are nonzero and balanced. We preserve
balance in each subsequent extraction. In describing the choice
of blocks, we count terms and take zero sums in $\proj(T)$.

We can stop extracting blocks as soon as the following configuration
occurs. Suppose two distinct directions contain $u,z\ge p$ terms,
respectively, with
$j$ terms off both and $u+j,z+j\le2p-2$. Use these directions
as coordinate axes and fix a short projected zero block on each. The first axis
permits its block to be reserved for at least $u-p+1$ first
coordinates. Adding the $j$ off-axis terms increases this to at least
$u-p+1+j$ by cyclic growth. For each first coordinate fix a
representation using the first axis and the off-axis terms, with a
reservation when possible. This fixes a shift of the second
coordinate. The second axis covers the entire second coordinate
and permits its own block to be reserved for at least $z-p+1$
values. Thus there are at least
$$
           p(u-p+1+j)+p(z-p+1)=pv
$$
increments. If the first coordinate of $\proj(d)$ is nonzero,
use $d$ along with the $j$ off-axis terms in the first-coordinate
count. If only its second coordinate is nonzero, include it on
the second axis. The hypotheses
on $u+j,z+j$ allow an increase of one in the relevant count, giving
$p$ additional increments.

For shifts in $H$ use the fixed representations from the ordinary
count. Partition the $p^2$ fibers according to which of the two
blocks are reserved, giving at most four classes. Some class has at least $\lceil p^2/4\rceil\ge p$
fibers, each using the same augmented sequence $W'$. Take $J$ from
\eqref{K} for $W'$. It is contained in $\sums(W')\subseteq E$.
Every $d\in H\setminus J$ gives a further increment throughout
that class. This proves both bounds in~\eqref{target}.

We next show how to continue the extraction while $r\ge3p-1$.
Call a direction \emph{critical} if at most $2p-2$ terms lie outside it.
If two directions are critical, each contains at least $r-2p+2\ge p+1$
terms, so the preceding argument applies.
With a unique critical direction, removal of a short zero block
on it preserves balance. Every other direction had at least
$2p-1$ outside it. Without a critical direction any short zero
block can be removed. Such a block exists since $r\ge3p-2$.
Each removal leaves $r\ge2p-1$ and increases $\delta$ by $p$
minus the length removed.

Call the remainder \emph{terminal} when $2p-1\le r\le3p-2$.
If its projection contains no short zero sum, then $r\le3p-3$
by~(ii) of Section~\ref{sec:notation}. When $a>p$, our aim is
to leave enough terms on a single direction to apply
Claim~\ref{detect} to this remainder. Put
$$
      m\in\{1,\ldots,p\},\qquad m\equiv L-2p+3\pmod p.
$$
For a terminal remainder without a short projected zero sum
the number of increments needed for the shift bound is $pw$, where
$$
       w=v+1-\delta\equiv m\pmod p,\qquad w\le p.
$$
For $w\le0$ completeness suffices. For $w=1$ any direction
containing a term suffices. For $w=p$ necessarily $v=p-1$ and
$\delta=0$, a separate case below. If even one singleton was
removed initially then $\delta\ge p-1$ and $w\le1$.

\begin{lemma}\label{reserve}
Suppose $a>p$, no singleton was removed initially, and
$2\le m\le p-1$. We can choose the blocks so that either the
case of two directions above applies, or we reach a balanced
terminal remainder $T$ with the following property. If $\proj(T)$
contains no short zero sum and $w>0$, then at least $w$ terms
of $\proj(T)$ lie in one direction.
\end{lemma}

\begin{proof}
Initially $L\ge pq-1\ge p^2-1$. The $p+1$ directions partition
the nonzero projections, so one direction $F$ has at least $p-1$
terms. Protect $m$ of them. At each stage write
$$
             r=ps+2p-3+m+\delta.
$$
Here $s=(L-2p+3-m)/p-t$ is an integer and decreases by one
at each extraction. At a terminal remainder $w=m+ps$. If $s<0$ then $w<0$, and we can
continue extracting blocks without protecting any terms.
At a long stage with $s=0$, the next removal gives $s<0$, so no
protection is needed then either. A terminal remainder with no
short zero sum and $w>0$ necessarily has $s=0$.

At any long stage with $s\ge1$ and at most one critical direction,
a critical direction different from $F$ allows removal on that
direction without touching the protected terms. If $F$ is critical,
it has at least $ps-1+\delta$ unprotected terms. If there are at
least $p$ such terms, remove a block from them. In the absence of
a critical direction, the $r-m$ unprotected terms contain a short
zero sum if $r-m\ge3p-2$. Thus the only cases still to check have
$$
       s=1,\quad \delta=0,\quad r=3p-3+m .
$$
There are $3p-3$ unprotected terms. Either no direction is critical,
or $F$ is the only one and it has exactly $p-1$ unprotected terms
and $2p-2$ terms outside it.

If the unprotected terms contain a short zero sum, remove it unless
this violates balance. Violation is possible only when $F$ is
critical and the block uses $p$ terms all outside $F$. In that case
remove a short zero block on $F$ instead, releasing protection.
There are $p-1+m\ge p$ terms on $F$. This preserves balance and
the outside zero block survives. If the remainder is still long,
the next extraction takes $s$ below zero, as required.

Suppose now that the unprotected terms have no short zero sum.
By Property C they form three classes of $p-1$ equal vectors in
distinct directions. If $F$ is one of those directions, remove
a short zero block on $F$ using protection if necessary.
Balance persists and the other two full classes remain, so either
the terminal condition holds or a further removal suffices.

Otherwise there are four directions and none is critical. Instead protect
$m$ terms of one of the three classes and release the terms on $F$. If $m<p-1$ the
unprotected terms now occupy four directions, so Property C
guarantees a short zero sum among them. For $m=p-1$ the same
conclusion solves the problem unless the newly unprotected sequence
also has no short zero sum. In that case the original $p-1$ terms
on $F$ must themselves be identical. We have four distinct vectors
each repeated $p-1$ times.

In this last situation two disjoint short zero sums exist. Indeed,
choose a short zero sum maximizing its largest multiplicity $c$.
One exists since $4p-4\ge3p-2$. If $2c\le p-1$ take it twice.
Otherwise write $c=p-\beta$ and let $a_i$ be the other counts, with
$\sum a_i\le \beta$. Here $2\le \beta\le(p-1)/2$, since $\beta=1$ would force
an equal vector in another class. Write $p=k\beta+\tau$, $1\le\tau<\beta$.
The $k$-fold relation with counts reduced modulo $p$ has counts
$\tau$ and $ka_i$, and length at most $\tau+k\beta=p$. Since $c+\tau<p$, it fits disjointly from
the original unless $(k+1)a_i\ge p$ for some $i$. But then the
$(k+1)$-fold relation reduced modulo $p$ has first count
$p-\beta+\tau>c$ and total length at most
$$
            2p-(k+1)\beta+(k+1)\sum_i a_i-p\le p,
$$
contradicting the choice of $c$. Remove one of the two short blocks.
The other survives, and any further extraction takes $s$ below zero.
This completes the proof.
\end{proof}

Unless the argument using two directions has already proved both
bounds, we may now assume that the remainder $T$ is terminal.
Thus $2p-1\le r\le3p-2$ and $1\le v\le p$.
Assume first that $\proj(T)$ has a short zero sum. If two directions
each contain at least $p$ terms, there are at most $2p-2$ terms
outside either one, so the two-direction argument applies.
Otherwise we can choose a short projected zero block $U$ so that
the projection of $Z=T\setminus U$ is capped.
If there is a direction with $h\ge p$ terms, balance gives $h\le2p-1$.
Pad its terms by $2p-1-h$ zeros and use the cyclic
Erd\H{o}s--Ginzburg--Ziv theorem. Removing the padding from the resulting
$p$-term zero sum leaves at least $h-p+1$ terms in $U$, as needed.
If no direction is so large, any short block works.

By balance and Lemma~\ref{plane}, $T$ covers $V$, so each
fiber contains at least $B$ elements. Reserving $U$ gives an
increment wherever $Z$ represents the projection. Since
$|Z|\ge p-2+v$, Lemma~\ref{plane} gives at least $pv$ increments.
Indeed, the only possible shortfall in this count occurs when
$|Z|=2p-2$ and $\proj(Z)$ misses one point. In that case $Z$
itself contains a projected zero block. At zero the empty
representation reserves this block as well as $U$, giving a
second increment and compensating for the missing point.
This gives the required bound on $|E|$. If $\delta\ge1$, it
also gives the shift bound with $J=\{0\}$. Henceforth assume $\delta=0$.

If $|U|<p$ and $v\le p-1$, the same argument gives at least
$p(v+1)$ increments since $|Z|\ge p-1+v$. If $|U|<p$ and $v=p$,
append the sum of $U$ to $W$, increasing the bound per fiber to $B+q$.
The remaining $Z$ has at least $2p-1$ terms. Use any $2p-1$ of
them in Claim~\ref{detect} with $w=1$. They have a nonempty
projected zero sum by the Davenport constant, so the exception
cannot occur. This gives the required $p^2(B+q)+pq$.

If $|U|=p$ and $v=p$, append the sum of $U$ to $W$ and replace $T$
by $Z$. Recompute $A,B,K$ for the enlarged $W$. In the new
notation $v=0$, $\delta=0$, and $\proj(T)$ is
capped of length $2p-2$. We already have the bound on $|E|$.
We defer the shift bound in this boundary case until we have
dealt with the other possible lengths of $Z$.

Consider, then, the case $|U|=p$ and $1\le v\le p-1$.
Write $W'$ for the sequence obtained by appending to $W$ the actual sum
of $U$. Since $|Z|=p-2+v\le 2p-3$, at most one direction
contains $p-1$ terms of $\proj(Z)$.

Suppose first that such a direction $F$ exists. Let $Y$ consist of
the $p-1$ terms of $Z$ projecting into $F$, and put
$R_0=Z\setminus Y$ and $X_0=T\setminus Y$.
In $V/F$ the $v-1$ terms of $R_0$ give at least $v$ residues. If
$\proj(d)\notin F$, adding $d$ gives at least $v+1$ residues.
The sums of $Y$ fill $F$, so reserving $U$ gives $p(v+1)$ increments.

Now let $\proj(d)\in F$ and call the cosets of $F$ rows.
Choose $v$ rows represented by sums of $R_0$ and fix such a
representative for each. Call these rows of type $1$ and use
$W_1=W'$ in them. Call the other $p-v$ rows of type $0$ and use
$W_0=W$. For each of these rows choose a representative from the
sums of $X_0$. This is possible since at least $p-1$ terms of
$X_0$ project outside $F$ by balance. Adding sums of $Y$ gives
at least $B+iq$ elements in each fiber of a row of type $i$.
We have thus obtained $pv$ increments, and we need $p$ more.
Let $K_i$ be the subgroup supplied by \eqref{K} for $W_i$.

If, for either $i$, the images of $Y$ in $G/K_i$ are given by a
section of $F$, take $J$ to be the preimage of that section's image.
Indeed, the $p-1$ terms of $Y$ cover $F$, and their sums
therefore represent the whole image of the section. Since
$K_i\subseteq\sums(W_i)$, we have
$J\subseteq\sums(W_i)+\sums(Y)\subseteq E$. For $d\notin J$
projecting into $F$, compare representatives from $Y$ at $x$ and
$x-\proj(d)$, adding $d$ to the latter. They differ modulo $K_i$
at each $x$, so one row of this type gives $p$ more increments.

If neither type admits such a section, use $J=K_0\cap K_1$.
Shifts in $H\setminus J$ give an additional increment at all
$p$ fibers of one row. For $0\ne\proj(d)\in F$ each row gives at
least one additional increment. Otherwise, in some row the sums of
$Yd$ would have unique lifts modulo $K_i$ at every point of $F$,
after removing the fixed row translation. Since $Y$ alone covers
$F$, the lift function would satisfy $f(0)=0$ and
$f(x+\proj(d))=f(x)+d$ modulo $K_i$. Cycling through the prime
order group $F$ gives the excluded section.

Suppose instead that every direction contains at most $p-2$
terms of $\proj(Z)$.
Let $J_0$ be the subgroup supplied by~\eqref{K} for $W'$.
For $d\in H\setminus J_0$, every point represented by $Z$
gives a further increment in addition to the one from reserving
$U$. There are at least $pv\ge p$ such points.
When $\proj(d)\ne0$, the projection of $Zd$ is capped. For
$v\le p-2$ its length $p-1+v$ gives $p(v+1)$ increments by reserving
$U$, so $J=J_0$ works. For $v=p-1$ this gives at least $p^2-1$.
A projected zero block in $Z$ supplies a second increment at zero.
We may therefore suppose the projection of $Z$ is zero-sum-free
of length $2p-3$.

By Lemma~\ref{lem:missing}, $M=V\setminus\sums(\proj(Z))$ has
at most two elements. The points missed after adjoining $d$ form
$M\cap(M+\proj(d))$. If the shift bound fails for some $d$ with
$\proj(d)\ne0$, this intersection is nonempty and $M$ consists
of exactly two points with difference $\pm\proj(d)$.
Their line avoids zero by the same lemma. The parallel
line $F$ through zero is therefore covered by $Z$. Since $Zd$ misses at most one point, a fiber with two lifts
distinct modulo $J_0$ would give the last increment by~\eqref{K}
applied to $W'$. Thus on $F$ the lifts from $Zd$ are
unique modulo $J_0$, giving a section by cycling with $d$ as above.
The two missing points determine $F$, and the lifts from $Z$ alone
determine the section on $F$. Thus every $d$ with $\proj(d)\ne0$
for which the shift bound fails belongs, modulo $J_0$, to the
image of this same section. Its preimage in $G$ contains $J_0$ and
is contained in $\sums(W')+\sums(Z)\subseteq E$. Take this preimage
as $J$. If there is no such shift, take $J=J_0$.

We return to the deferred case $v=0$, which arose by appending
the sum of a block of length $p$ to $W$. Here $\delta=0$, and
$\proj(T)$ is capped of length $2p-2$. By Lemma~\ref{plane},
$T$ misses at most one point. For $d\in H\setminus K$ we
gain an increment by \eqref{K} in every represented fiber.
If one point is missing from the projection of the sums of $T$,
its fiber in $E$ still has at least $B-q$ elements. Indeed, the
remainder before the last extraction covered $V$, and at that
stage the bound per fiber was $B-q$. Consequently
$$
 |E\cup(E+d)|\ge(p^2-1)(B+q)+B-q
       =p^2B+(p^2-2)q\ge p^2B+pq.
$$
If $T$ contains a short projected zero block, reserve it.
For $\proj(d)\ne0$ the remaining terms
together with $d$ have at least $p-1$ nonzero projections, giving
at least $p$ sums. Also $Td$ covers $V$ since $T$ misses at most
one point. This proves the shift bound with $J=K$ in this case.
If there is no short projected zero block, we shall include $v=0$
in the choice of the subgroup $J$ below.

We now consider a terminal remainder $T$ for which $\proj(T)$
contains no short zero sum. Then $1\le v\le p-1$. The projection
is capped, since $p$ terms in any one direction would contain
a short zero sum. It covers $V$ by Lemma~\ref{plane} and contains
a nonempty zero sum since $|T|\ge\D(V)=2p-1$.

Suppose first that $a>p$ and put $w=v+1-\delta$. If $w\le0$,
the estimate $|E|\ge p^2B$ suffices for both inequalities
in~\eqref{target}. If $\delta\ge1$ and $w>0$, then $w\le v$.
There are at least $w$ terms on a direction, by
Lemma~\ref{reserve} for $w\ge2$ (then $m=w$), and trivially for
$w=1$. Keep $2p-2+w$ terms of $T$, retaining $w$ on that direction.
Claim~\ref{detect} gives $|E|\ge b(L-b+3)$, since
the retained sequence has a nonempty projected zero sum. Use $J=\{0\}$.

If $\delta=0$ and $1\le v\le p-2$, Lemma~\ref{reserve} gives a
direction with at least $v+1$ terms. For $v=p-1$, Property C gives
a direction with $p-1$ terms. Claim~\ref{detect} with $w=v$ applied
to $T$ gives the bound on $|E|$ in both cases. When $v\le p-2$ the same
direction remains available for the application with $w=v+1$
after adding a shift.

We next treat the case $a=p$, still assuming $1\le v\le p-1$
and that $\proj(T)$ has no short zero sum. Here $H$ is cyclic
of order $q$.
Appending the sum of a projected zero block in $T$ to $W$ gives
a zero-sum-free sequence in $H$, so $t+1\le q-1$. Conversely,
$pt\ge pq-1-r\ge pq-3p+2$, hence $t=q-2$. Each fiber contains
at least $q-1$ elements by partial sums. By Section~\ref{sec:notation}(ii),
there is a projected zero block in $T$ of length at most $2p-v$, leaving
at least $2v-2$ terms unused. Any sum of those unused terms lies
in a fiber with all $q$ elements, since adjoining the block to $W$
gives a zero-sum-free sequence of length $q-1$. At least $p(2v-p)$
such fibers exist by Lemma~\ref{plane} applied to $2v-2$ terms
when this bound is positive. Consequently
$$
 |E|\ge p^2(q-1)+p(2v-p)=pqv+p(q-2)(p-v)\ge pqv .
$$
Since $B=0$, this gives $|E|\ge b(L-b+2)$ and, when $\delta\ge1$, even
$|E|\ge b(L-b+3)$. If $\delta=0$ and $v=1$, the lower bound
of $q-1$ per fiber already gives $p^2(q-1)\ge 2pq$ for $p\ge5$ or
$q\ge3$. At $p=3,q=2$ we may instead use
Claim~\ref{detect} on $Td$ when its projection is capped with $w=2$, since six
nonzero terms in four directions force two on a direction.

For $2\le v\le p-2$ with $\delta=0$, consider a shift with nonzero
projection for which $Td$ remains capped. If a nonempty projected
zero block of $T$ has length at most $2p-1-v$, it leaves at least
$2v-1$ terms. Take $2v-1$ such terms and $d$. These $2v$ terms
give at least $p(2v-p+2)$ sums by Lemma~\ref{plane} when the bound
is positive. The corresponding fibers are full by the unused block,
so the surplus over $b(L-b+3)$ is at least
$$
        p^2(q-1)+p(2v-p+2)-pq(v+1)=p(q-2)(p-v-1)\ge0.
$$
Otherwise Theorem~1.4 of \cite{EG} gives a direction with $p-1$
terms, sufficient for Claim~\ref{detect} with $w=v+1$ on $Td$.
This accounts for all shifts with nonzero projection for which
the enlarged projected sequence remains capped.

This establishes the bound on $|E|$ in the current induction step.
For the shift bound it remains to choose a single subgroup $J$
when $\delta=0$ and $\proj(T)$ has no short zero sum. This
includes the boundary case $v=0$.
We first assume $0\le v\le p-2$. For
$d\in H\setminus K$ and $v\ge1$, inequality~\eqref{K} gives an
increment in each of the $p^2$ fibers, and $p^2\ge p(v+1)$.
For $v=0$ the preceding boundary count applies. For a shift with
nonzero projection leaving $Td$ capped, use Claim~\ref{detect}
with $w=v+1$ as justified above, unless the bound was proved
directly. At $v=0$ the claim needs just one term on a direction.
The exception in Claim~\ref{detect} requires the images of
$Td$ modulo $K$ to generate the image of a section over $V$.
The capped projection of $T$ spans $V$ since $|T|\ge2p-2>p-1$.
Thus the terms of $T$ alone generate that same image. This is possible only at $v=0$, and
$T$ then has zero-sum-free projection, since the sum of any
ordinary projected zero block cannot lie in $K$. Its sums cover
$V$ by the prime case. Thus the preimage of this section in $G$
lies in $A+\sums(T)\subseteq E$.

It remains to examine nonzero projections of $d$ on a direction
containing $p-1$ terms of $T$. Their projections all equal a vector
$e$, since a zero-sum-free sequence of $p-1$ terms in $C_p$ visits every
point by partial sums in every ordering, and adjacent swaps force
equality. Call the actual terms $a_1,\ldots,a_{p-1}$.

For either sign take a projected zero block given by $\pm d$ and
$c$ of the $a_j$, with $1\le c\le p-1$ determined by the sign.
If its sum in $H$ is outside $K$, comparing inclusion and omission
of this block gives an increment by \eqref{K} at every sum of the
remaining ordinary terms. They have length at least $p-1+v$, so
there are at least $p(v+1)$ such sums by Lemma~\ref{plane}
(take exactly $p-1+v\le2p-3$ of them). All fibers of $T(\pm d)$
occur, and the two signs give translates of the same enlarged
sumset.

Otherwise all these signed block sums belong to $K$. The two
signs require complementary counts $c,p-c$. Choose the two
subcollections to cover all indices with one repeated index $i$,
arbitrary. Adding the two sums shows that
$\sum_j a_j+a_i\in K$ for every $i$. Thus the $a_j$ are congruent
modulo $K$ with common image of order $p$, and $d$ maps to a
multiple of this image. This gives a section of the direction
whose image is covered by the sums of its $p-1$ terms modulo $K$.

Call a direction compatible if it contains $p-1$ terms of $T$
whose images modulo $K$ coincide and have order $p$.
If the terms of $T$ generate the image of a section over $V$ modulo
$K$, take its preimage as $J$. This subgroup contains all the
exceptional shifts found above. Otherwise, let $J/K$ be generated
by the common images associated with the compatible directions.
There are at most two such directions since $|T|<3p-3$. If there
are none, then $J=K$. For each compatible direction the $p-1$
terms represent the entire cyclic subgroup generated by their
common image. When there are two directions these representations
use disjoint positions. It follows in all cases that the sums of
$T$ represent $J/K$ and $J\subseteq A+\sums(T)\subseteq E$.
This proves the shift bound throughout this range.

The last case for odd $a$ is $v=p-1$, with $\delta=0$ and
no short zero sum in $\proj(T)$.
Since $|T|=3p-3$, Property~C gives
$\proj(T)=u^{p-1}(u')^{p-1}c^{p-1}$ for three vectors $u,u',c$
in distinct directions. We need an increment at every point.
Work modulo $K$ and call a point $y$ constant if all sums of $T$
over it have the same image, denoted $f(y)$. If the shift bound
fails for $d$, then~\eqref{K} implies that some fiber for $Td$ is
constant. Say this
fiber is over $y'$. Since $T$ covers the plane, the sums of $T$
over $y'$ and those over $y=y'-\proj(d)$ translated by $d$ are
two nonempty families in that fiber. Thus both points are
constant for $T$, and the image of $d$ is
\begin{equation}\label{diff}
                     f(y')-f(y)
\end{equation}
with $y'=y$ allowed. It suffices to find a
subgroup containing all these differences whose elements are
represented by sums of $T$ modulo $K$. Its preimage lies in $E$.
For fewer than two constant points the trivial image suffices.

Suppose henceforth that at least two points are constant.
If two terms of the same projected type differed modulo $K$,
we could use either of them and represent any prescribed remaining
projection using the other two types. Every fiber would then have
two distinct lifts modulo $K$, a contradiction. Write $U,U',C$
for the common images of the three types in $G/K$. They cannot
all be killed by $p$. Indeed, writing $c=\rho u+\tau u'$,
comparison at one constant point using zero and one copy of $C$
would give $C=\rho U+\tau U'$. All projected zero sums would then
lie in $K$, which is impossible.

Choose the basis so $pU\ne0$, taking $pU'=0$ if a type killed
by $p$ exists. For distinct constant points $(x,y)$ and
$(x+k,y+l)$, use representatives $0\le k,l<p$. For every
$z=0,\ldots,p-1$ use $z$ copies of $C$ in both representations
and fill with the basis terms. In particular the first point is
represented modulo $K$ by
$$
 [x-\rho z]_p U+[y-\tau z]_p U'+zC,
$$
where $[\cdot]_p$ denotes the least nonnegative residue. Subtracting
this expression from the representation of the second point gives
$$
                   kU+lU'-I_1(z)pU-I_2(z)pU',
$$
where $I_1(z)$ indicates $[x-\rho z]_p+k\ge p$ and $I_2(z)$ indicates
$[y-\tau z]_p+l\ge p$.
Since $\rho,\tau\ne0$, the indicators are one exactly $k,l$
times respectively. The expression is independent of $z$.

If $pU'=0$, then $k=0$ and the differences lie in the subgroup
generated by $U'$, covered by its $p-1$ copies. Otherwise all
three types have nonzero $p$-multiples. Both $k,l$ are nonzero.
Indeed, a single nonconstant indicator with nonzero weight
would contradict independence of $z$. Each of $I_1$ and $I_2$
determines the other because both weights are nonzero. Since
both indicators take the values $0$ and $1$, they either coincide
or are complementary. In the first case
$l=k$, $pU=-pU'$ and the difference is $k(U+U')$. In the second,
$l=p-k$, $pU=pU'$ and it is $k(U-U')$.

When all three $p$-multiples are nonzero, this argument works
in any basis chosen from the three types. All pairs of distinct constant points have slope $1$ or
$-1$. They have just one slope in each basis, since a noncollinear
triple determines three directions.
If the slope is $1$ for any basis, the order-$p$ subgroup generated
by the sum of its two lifts contains every difference in
\eqref{diff} and is represented using equal counts of the two.
If it were $-1$ in every basis, the three pairwise differences
of $u,u',c$ would be parallel to the line of constant points. Thus
$c=\rho u+(1-\rho)u'$ for an integer $2\le\rho\le p-1$.
But $c+(p-\rho)u+(\rho-1)u'=0$ is an available zero sum
of length $p$, a contradiction. Consequently a single subgroup
contains every difference in \eqref{diff}. Its preimage in $G$
is contained in $E$ because we can add any element of $K$ using
the disjoint blocks in $W$. This completes the induction for odd $a$.

Finally suppose that $a$ is even and write $b=2q$.
We prove the bound on $|E|$ by induction on $a$, using the result
for odd $a$ whenever it applies. It suffices to consider $L\ge b$,
since partial sums give the bound for shorter sequences. We apply
the induction hypothesis to $C_{a/2}\oplus C_b$ and
$H=2G\simeq C_{a/2}\oplus C_q$. If all projections in $G/H=C_2^2$
lie in a direction, $S$ lies in an index-two subgroup. Its exponent
must be $b$, as exponent $q$ would imply $L\le2q-2$. This gives
an index-two subgroup isomorphic to $C_{a/2}\oplus C_b$.
Applying the induction hypothesis in that subgroup gives $|E|\ge b(L-b+2)$.

Otherwise at least two nonzero projected values occur.
Retain one term of each nonzero value of odd multiplicity if there
are two or three such values. If there is only one, retain one
term of this value and two of a different nonzero value. If all
multiplicities of nonzero values are even, retain two terms of
each of two distinct nonzero values. Among the remaining terms,
form singleton blocks from zero projections and pair the terms
of each nonzero projection. The block sums form a zero-sum-free
sequence $W$ of length $t$ over $H$.
With $r$ terms kept, $A=\sums(W)$ and $B=q(t-q+2)$, it suffices
to get $4B+2q(r-2)$ because $2t+r\ge L$. Indeed,
$$
 b(L-b+2)\le 2q(2t+r-2q+2)=4B+2q(r-2).
$$
The retained projections cover all four points. As before, each
fiber has at least $B$ elements and each additional reserved
block gives an increment of $q$.

Two distinct retained projections need no increments. For $u,u,v$
with $u\ne v$ reserve the pair at $0,v$, obtaining two increments. For $u,u,v,v$
reserve both pairs at zero and one pair each at $u,v$, obtaining
four increments.

\Needspace{14\baselineskip}
Finally suppose all three nonzero projections occur once, with lifts $x,y,z$
and sum $D=x+y+z$. At zero the whole triple gives an increment.
The other fibers have pairs of representations with differences
$D-2x,D-2y,D-2z$, respectively, by comparing one term with the
other two. These differences sum to $D$. For $h\in H$ write
$\Delta(h)=|(A+h)\setminus A|$. This is half the cardinality of
the symmetric difference of $A$ and $A+h$. The triangle inequality
for symmetric difference and translation invariance give
$\Delta(h+h')\le\Delta(h)+\Delta(h')$. Hence the three fibers
over the nonzero points together contain at least
$$
 \begin{aligned}
 &3|A|+\Delta(D-2x)+\Delta(D-2y)+\Delta(D-2z)\\
 &\hspace{12mm}\ge 3|A|+\Delta(D)
    =2|A|+|A+\{0,D\}|\ge3B+q,
 \end{aligned}
$$
where the final inequality follows by applying the induction
hypothesis to $W$ and $WD$. Together with the $B+q$ elements
over zero this gives $4B+2q$, as required for $r=3$.
\end{proof}

\section*{\bf Acknowledgement}
\noindent This work was supported by the National Natural Science
Foundation of China, grant nos.~12271520 and~12371335.

\section*{\bf Declaration of generative AI and AI-assisted technologies}
\noindent The authors used a large language model during the preparation of this
manuscript for assistance with mathematical exploration, checking
arguments, organization and language editing. The authors are responsible
for the mathematical statements, proofs, references and final text.

\Needspace{14\baselineskip}
\bigskip
\begingroup
\small
\raggedright
\noindent\textbf{Jiangtao Peng}\\
College of Science, Civil Aviation University of China,\\
Tianjin 300300, P.R. China\\
\textit{E-mail address}: \href{mailto:jtpeng1982@aliyun.com}{jtpeng1982@aliyun.com}\par

\medskip
\noindent\textbf{Guoqing Wang}\\
School of Mathematical Sciences, Tiangong University,\\
Tianjin 300387, P.R. China\\
\textit{E-mail address}: \href{mailto:gqwang1979@aliyun.com}{gqwang1979@aliyun.com}\par

\medskip
\noindent\textbf{Xiangneng Zeng}\\
Sino-French Institute of Nuclear Engineering and Technology,\\
Sun Yat-Sen University, Guangzhou 510275, P.R. China\\
\textit{E-mail address}: \href{mailto:zengxneng@mail.sysu.edu.cn}{zengxneng@mail.sysu.edu.cn}\par
\endgroup
\end{document}